\documentclass[11pt,reqno]{amsart}

\usepackage[T1]{fontenc}
\usepackage{lmodern}
\usepackage{amsmath,amssymb,amsthm,mathrsfs}
\usepackage[letterpaper,top=1.05in,bottom=1.05in,textwidth=5.6in,centering]{geometry}
\usepackage[hidelinks]{hyperref}
\usepackage{microtype}
\hypersetup{
  pdftitle={Central sequences and McDuff decompositions of the Thompson group factor},
  pdfauthor={Baojie Jiang and Wenming Wu},
  pdfkeywords={Thompson group, super McDuff factors, intermediate subfactors, central sequences, McDuff decompositions, Jones index}
}

\newtheorem{theorem}{Theorem}[section]
\newtheorem{proposition}[theorem]{Proposition}
\newtheorem{lemma}[theorem]{Lemma}
\newtheorem{corollary}[theorem]{Corollary}
\theoremstyle{remark}
\newtheorem{remark}[theorem]{Remark}
\newtheorem*{remark*}{Remark}

\newcommand{\Ad}{\operatorname{Ad}}

\newcommand{\id}{\operatorname{id}}
\newcommand{\N}{\mathbb N}
\newcommand{\Z}{\mathbb Z}
\newcommand{\C}{\mathbb C}
\newcommand{\vtensor}{\mathbin{\overline\otimes}}
\newcommand{\Mtail}{\mathcal C_+}
\newcommand{\Minner}{\mathcal C_-}

\title[Central sequences and McDuff decompositions]{Central sequences and McDuff
  decompositions of the Thompson group factor}
\author{Baojie Jiang}
\address[Baojie Jiang]{School of Mathematical Sciences, Chongqing Normal University,
University Town, Shapingba District, Chongqing 401331, China}
\email{jiangbaojie@gmail.com}

\author{Wenming Wu}
\address[Wenming Wu]{School of Mathematical Sciences, Chongqing Normal University,
University Town, Shapingba District, Chongqing 401331, China}
\email{wuwm@amss.ac.cn}
\date{December 2, 2026}

\begin{document}

\begin{abstract}
  Consider the Thompson group $F$ and its commutator subgroup $F'=[F,F]$.
  Let $\mathcal M$ and $\mathcal P$ be the group von Neumann algebras of $F$ and
  $F'$, respectively.
  We prove that $\mathcal M'\cap \mathcal P^\omega\subseteq \mathcal P'\cap \mathcal M^\omega$ is
  an irreducible inclusion of $\mathrm{II}_1$ factors, where $\omega$ is any free
  ultrafilter on $\N$.
  For any intermediate von Neumann algebra $\mathcal P\subseteq \mathcal Q\subseteq \mathcal M$,
  the central sequence algebra $\mathcal Q'\cap \mathcal Q^\omega$ is therefore a $\mathrm{II}_1$
  factor, so $\mathcal Q$ is super McDuff.
  The case $\mathcal Q=\mathcal M$ answers a question of Kunnawalkam Elayavalli.
  We also show that if $\mathcal Q\cong \mathcal N\vtensor \mathcal R$, where $\mathcal N$ is a
  $\mathrm{II}_1$ factor and $\mathcal R$ is the hyperfinite $\mathrm{II}_1$ factor, then
  $\mathcal N\cong \mathcal Q$.
  Thus $\mathcal Q$ admits no McDuff decomposition.
  For nested intermediate factors $\mathcal Q_1\subseteq \mathcal Q_2$, the inclusion
  $\mathcal M'\cap \mathcal Q_1^\omega\subseteq \mathcal M'\cap \mathcal Q_2^\omega$ is
  irreducible and has Jones index $[\mathcal Q_2:\mathcal Q_1]$, possibly infinite.
\end{abstract}

\maketitle

\section{Introduction}
A central sequence in a finite tracial von Neumann algebra is a bounded sequence
that asymptotically commutes, in the trace $2$-norm, with every element of the
algebra.
Let $\omega$ be an arbitrary free ultrafilter on $\N$.
For a finite tracial von Neumann algebra $\mathcal S$, the notation
$\mathcal S^\omega$ denotes its tracial ultrapower and
$\mathcal S_\omega=\mathcal S'\cap\mathcal S^\omega$ its central sequence algebra.
McDuff \cite{McD70} showed that, for a $\mathrm{II}_1$ factor $\mathcal S$
with separable predual, $\mathcal S_\omega$ is nonabelian precisely when
$\mathcal S\cong \mathcal S\vtensor \mathcal R$, where $\mathcal R$ denotes the hyperfinite $\mathrm{II}_1$
factor.
Such a factor is called \emph{McDuff}.

For a McDuff factor $\mathcal S$, this characterization leads to two questions. When is the central
sequence algebra $\mathcal S_\omega$ itself a $\mathrm{II}_1$ factor? In this case
$\mathcal S$ is called \emph{super McDuff} \cite[Definition~4.11]{GH17}.
Can $\mathcal S$ be written as $\mathcal N\vtensor \mathcal R$ with $\mathcal N$ a non-McDuff $\mathrm{II}_1$
factor? Such a factorization is called a \emph{McDuff decomposition}
\cite{IS19}.

Dixmier and Lance \cite{DL69} proved that $\mathcal R_\omega$ is a factor.
They also constructed a group $K$ for which the McDuff factor
$\mathcal L(K)\vtensor \mathcal R$ has a central sequence algebra with nontrivial center
\cite[Proposition~24]{DL69} (see also \cite[Example~6.1.3]{AGKE22}).
For a discrete group $G$, let $\mathcal L(G)$ denote its group von Neumann algebra.

Even among super McDuff factors the answer to the decomposition question
varies. Let $\mathbb F_2$ be the free group on two generators.
Dixmier and Lance~\cite[Proposition~19]{DL69} proved that
$\mathcal L(\mathbb F_2)\vtensor \mathcal R$ is super McDuff. If
$\mathcal L(\mathbb F_2)\vtensor \mathcal R\cong \mathcal N\vtensor \mathcal R$ with $\mathcal N$ non-McDuff, then
$\mathcal N$ is a non-Gamma factor by \cite[Proposition~6.1.5]{AGKE22}.
Since $\mathcal L(\mathbb F_2)$ is also a non-Gamma factor,
Popa~\cite[Theorem~5.1]{Pop07} shows that $\mathcal N$ is stably isomorphic to
$\mathcal L(\mathbb F_2)$. For an example with no McDuff decomposition, consider
\[
 \mathcal L\Bigl(\bigoplus_{n\ge1}\mathbb F_2\Bigr)
 \cong\overline{\bigotimes_{n\ge1}}\mathcal L(\mathbb F_2).
\]
Its central sequence algebra is a factor by \cite[Proposition~20]{DL69}.
More generally, let $\mathcal S$ be a countably infinite tensor product of non-Gamma
$\mathrm{II}_1$ factors with separable predual.
Marrakchi~\cite[proof of Corollary~G]{Mar18} showed that $\mathcal S$ is super McDuff
(see also \cite[Proposition~6.1.7]{AGKE22}). The corollary states that
if $\mathcal S\cong \mathcal N\vtensor \mathcal R$ for a $\mathrm{II}_1$ factor $\mathcal N$, then $\mathcal N\cong \mathcal S$.

We study these questions for Thompson's group $F$. Let $F'=[F,F]$,
$\mathcal P=\mathcal L(F')$ and $\mathcal M=\mathcal L(F)$.
Jolissaint \cite{Jol98} proved that $\mathcal M$ is McDuff, and Kunnawalkam Elayavalli
\cite[Problem~21]{KE26} asked whether $\mathcal M$ is super McDuff.
Both questions also arise for the
intermediate von Neumann algebras $\mathcal P\subseteq \mathcal Q\subseteq \mathcal M$.
Indeed, Jolissaint showed that $\mathcal P\subseteq \mathcal M$ has the relative McDuff
property, so $\mathcal M'\cap \mathcal P^\omega$ is nonabelian
\cite[p.~1103, remark following Corollary~2.7]{Jol98}.
Denote the center of a von Neumann algebra $\mathcal A$ by $\mathcal Z(\mathcal A)=\mathcal A'\cap \mathcal A$.
An intermediate algebra $\mathcal Q$ is a factor because $\mathcal Z(\mathcal Q)\subseteq \mathcal P'\cap \mathcal M=\C1$
(see Section~\ref{sec:preliminaries}), and it is McDuff since
$\mathcal M'\cap \mathcal P^\omega\subseteq \mathcal Q_\omega$. A partial answer
to the decomposition question was known for $\mathcal P$.
Jolissaint~\cite[Proposition~2.1]{Jol05} showed that $\mathcal P$ is inner asymptotically commutative.
The obstruction of Chifan, Sinclair and Udrea \cite[Proposition~4.8]{CSU16}
then excludes $\mathcal P\cong \mathcal N\vtensor \mathcal R$ when $\mathcal N$ is full, that is, when
$\mathcal N_\omega=\C1$ (see also Ioana's argument in
\cite[Proposition~6.2.11]{AGKE22}).
Jolissaint~\cite[Proposition~2.3]{Jol05} also proved that $\mathcal P$ is
approximately normal in $\mathcal M$. For $x\in \mathcal M\setminus \mathcal P$, approximate
normality gives a bounded sequence in $\mathcal M$ asymptotically commuting with
$\mathcal P$ and a subsequence along which the commutator with $x$ is bounded away
from zero in $2$-norm. Taking this subsequence in the ultrapower yields
$(\mathcal P'\cap \mathcal M^\omega)'\cap \mathcal M=\mathcal P$.

We prove that every such $\mathcal Q$ is super McDuff and that none admits a
McDuff decomposition.

\begin{theorem}\label{thm:main}
Let $F$ be Thompson's group, $F'=[F,F]$, $\mathcal P=\mathcal L(F')$ and $\mathcal M=\mathcal L(F)$. Then
\[
 \Minner=\mathcal M'\cap \mathcal P^\omega\ \subseteq\ \mathcal P'\cap \mathcal M^\omega=\Mtail
\]
is an irreducible inclusion of $\mathrm{II}_1$ factors. For every
intermediate von Neumann algebra $\mathcal P\subseteq \mathcal Q\subseteq \mathcal M$ the following hold.
\begin{enumerate}
\item The central sequence algebra $\mathcal Q'\cap \mathcal Q^\omega$ is a $\mathrm{II}_1$
factor satisfying $\Minner\subseteq \mathcal Q'\cap \mathcal Q^\omega\subseteq\Mtail$.
In particular, $\mathcal Q$ is super McDuff.
\item If $\mathcal Q\cong \mathcal N\vtensor \mathcal R$ for a $\mathrm{II}_1$ factor $\mathcal N$, then
$\mathcal N\cong \mathcal Q$. In particular, $\mathcal Q$ admits no McDuff decomposition.
\end{enumerate}
\end{theorem}

For every intermediate $\mathcal Q$ we have $\mathcal Z(\mathcal Q_\omega)\subseteq\Minner'\cap\Mtail$,
so irreducibility gives the factoriality of all the $\mathcal Q_\omega$ at once,
including when $[\mathcal M:\mathcal Q]=\infty$.
When $[\mathcal M:\mathcal Q]<\infty$, the super McDuffness of $\mathcal Q$ also follows from that of
$\mathcal M$ by the finite-index permanence theorem of Kunnawalkam Elayavalli
and Gao \cite{KEG25}.
Every intermediate $\mathcal Q$ is also nonamenable. Indeed, $F'$ contains
an affine copy of the nonamenable group $F$ \cite{OAI26}
(see also \cite[Theorem~0.1]{KL26}), and $\mathcal Q$ has a trace-preserving
conditional expectation onto the corresponding group von Neumann algebra.
In particular, $F$ gives a nonamenable super McDuff
group factor $\mathcal L(F)$ with no McDuff decomposition.

For a finite tracial von Neumann algebra $\mathcal B$ with separable predual,
Corollary~\ref{cor:tensor-center} gives
$\mathcal Z((\mathcal Q\vtensor \mathcal B)_\omega)=1\otimes \mathcal Z(\mathcal B_\omega)$.
For a $\mathrm{II}_1$ factor $\mathcal B$ this says that $\mathcal Q\vtensor \mathcal B$ is super
McDuff exactly when $\mathcal Z(\mathcal B_\omega)=\C1$, answering the tensor product
question of Atkinson, Goldbring and Kunnawalkam Elayavalli
\cite[Question~6.1.10]{AGKE22} when one of the two super McDuff factors is an intermediate $\mathcal Q$.
For nested intermediate factors $\mathcal Q_1\subseteq \mathcal Q_2$,
Theorem~\ref{thm:slope-index} gives
$[\mathcal M'\cap \mathcal Q_2^\omega:\mathcal M'\cap \mathcal Q_1^\omega]=[\mathcal Q_2:\mathcal Q_1]$,
where both relative commutants are taken with respect to the same ambient
factor $\mathcal M$.
In particular, $\Minner\subseteq \mathcal M_\omega$ is irreducible and has
infinite index.

The Fourier localization estimate of Proposition~\ref{prop:local} gives
\[
 \mathcal P'\cap\mathcal M^\omega
 =\bigcap_{m\ge2}\mathcal L(K_{J_m})^\omega,\qquad
 J_m=[2^{-m},1-2^{-m}],
\]
where $K_{J_m}$ fixes $J_m$ pointwise. The estimate uses the four-interval
argument from Kim and Lodha's exposition \cite[Section~2]{KL26} of
OpenAI's proof of the nonamenability of $F$ \cite{OAI26}.
Bruce and Geffen \cite[Lemmas~4.3--4.6]{BG26} use endpoint Haar
coordinates and continuous Rokhlin towers in their study of
$C^*_\lambda(F)$. From affine endpoint coordinates we obtain finite
partitions of unity by spectral projections with the overlap formula
\eqref{eq:mismatch}. In Proposition~\ref{prop:irr} these projections turn
an averaged commutator estimate into a lower bound on the $2$-norm of
the commutator with a single unitary in $\Minner$.

For the decomposition result, we use the same projections to combine
affine copies of $\mathcal M$ near an endpoint.
Under each fixed endpoint shift, the embeddings $\mathcal M\to\mathcal P$
and their translates agree after left multiplication by projections whose
traces tend to $1$. The resulting commutator estimate holds uniformly on
the operator norm unit ball of $\mathcal M$ and yields an embedding
$\mathcal M^\omega\hookrightarrow\Minner$.

Section~\ref{sec:preliminaries} recalls tracial ultrapowers and the
properties of Thompson's group used in the proofs.
Section~\ref{sec:fixed} proves irreducibility and the tensor product
formula. Section~\ref{sec:decomposition} rules out McDuff decompositions,
and Section~\ref{sec:slope-index} computes the Jones indices of the
relative commutant inclusions.

\section{Preliminaries}\label{sec:preliminaries}

\subsection{Tracial ultrapowers}
A finite tracial von Neumann algebra $(\mathcal S,\tau)$ consists of a finite
von Neumann algebra $\mathcal S$ with unit $1$ and a faithful normal tracial state
$\tau$.
The unitary group of $\mathcal S$ is denoted by $\mathrm U(\mathcal S)$.
The space $L^2(\mathcal S)$ is the completion of $\mathcal S$ in the norm
$\|x\|_2=\tau(x^*x)^{1/2}$.
We use $[x,y]=xy-yx$ for the commutator and
$\Ad(u)(x)=uxu^*$ for conjugation by $u\in \mathrm U(\mathcal S)$.
For a von Neumann subalgebra $\mathcal B\subseteq \mathcal S$, denote by
$E_{\mathcal B}:\mathcal S\to \mathcal B$
the trace-preserving conditional expectation. Its extension to $L^2(\mathcal S)$
is the orthogonal projection onto $L^2(\mathcal B)$.

For a set $A$, $\mathbf 1_A$ denotes its characteristic function, and
$\mathbf 1$ denotes the constant function $1$.
For a self-adjoint element $x\in\mathcal S$ and a Borel set
$B\subseteq\mathbb R$, the spectral projection $\mathbf 1_B(x)$ belongs to
$\mathcal S$ and is defined by Borel functional calculus.

The tracial ultrapower of $\mathcal S$ with respect to $\omega$ is
\begin{align*}
 \mathcal S^\omega &= \ell^\infty(\N,\mathcal S)/\mathcal I_\omega(\mathcal S),\\
 \mathcal I_\omega(\mathcal S)&=
  \bigl\{(x_n)\in\ell^\infty(\N,\mathcal S):\lim_{n\to\omega}\|x_n\|_2=0\bigr\}.
\end{align*}
We view $\mathcal S$ as the diagonal subalgebra of $\mathcal S^\omega$ and $\mathcal B^\omega$ as
a subalgebra of $\mathcal S^\omega$. For $x=(x_n)_\omega\in \mathcal S^\omega$, the trace
and the conditional expectation onto $\mathcal B^\omega$ are given by
\[
 \tau(x)=\lim_{n\to\omega}\tau(x_n),\qquad
 E_{\mathcal B}^\omega(x)=(E_{\mathcal B}(x_n))_\omega.
\]
We use $\mathcal S_\omega=\mathcal S'\cap \mathcal S^\omega$ for the central sequence algebra.
For a $\mathrm{II}_1$ factor $\mathcal N$ with separable predual, McDuff's theorem
\cite{McD70} gives $\mathcal N\cong \mathcal N\vtensor \mathcal R$ if and only if $\mathcal N_\omega$ is
nonabelian. We call $\mathcal N$ \emph{super McDuff} if $\mathcal N_\omega$ is a
$\mathrm{II}_1$ factor \cite[Definition~4.11]{GH17}, and \emph{full} if
$\mathcal N_\omega=\C1$ \cite{Con76}.
For an inclusion $\mathcal A\subseteq \mathcal B$ of $\mathrm{II}_1$ factors, we use
$[\mathcal B:\mathcal A]=\dim_{\mathcal A} L^2(\mathcal B)$ for the Jones index,
where the dimension is taken as a right $\mathcal A$-module and may be infinite.

\subsection{Thompson's group \texorpdfstring{$F$}{F}}
Thompson's group $F$ consists of increasing piecewise linear homeomorphisms
of $[0,1]$ with finitely many breakpoints in $\Z[1/2]$ and slopes in $2^\Z$
\cite[\S1]{CFP96}. Every $g\in F$ preserves $\Z[1/2]\cap[0,1]$.

For a closed interval $I\subseteq[0,1]$, define the subgroups
\[
 F_I=\{g\in F:g(t)=t\ \forall t\notin I\},\quad
 K_I=\{g\in F:g(t)=t\ \forall t\in I\}.
\]
A \emph{standard dyadic interval} has the form $I=[k2^{-n},(k+1)2^{-n}]$
with $n\ge0$ and $0\le k<2^n$ integers.
The affine map from $[0,1]$ onto $I$ is $\rho_I(t)=k2^{-n}+2^{-n}t$.
For~$h\in F$, let $h_I$ be the extension of $\rho_I h\rho_I^{-1}$
by the identity off $I$. The map $h\mapsto h_I$ is a group isomorphism
from $F$ onto $F_I$.

Let $\chi=(\chi_0,\chi_1):F\to\Z^2$ be the abelianization map.
In terms of the one-sided derivatives at $0$ and $1$, it is given by
\begin{equation}\label{eq:slopes}
 \chi(g)=\bigl(-\log_2 g'(0+),-\log_2 g'(1-)\bigr).
\end{equation}
For any $g\in F$ there is an $m\ge2$ such that
\begin{align*}
 g(t) &=2^{-\chi_0(g)}t\quad(0\le t\le2^{-m}),\\
 g(t) &=1-2^{-\chi_1(g)}(1-t)\quad(1-2^{-m}\le t\le1).
\end{align*}
Thus $\ker\chi=F'$ consists of the elements
that are the identity near both endpoints \cite[Theorem~4.1]{CFP96}.

For a discrete group $G$ with identity $e$, the left regular representation
$\lambda_G$ on $\ell^2(G)$ is given by $\lambda_G(g)\delta_h=\delta_{gh}$,
where $\delta_h$ is the point mass at $h$. The group von Neumann algebra
$\mathcal L(G)=\lambda_G(G)''$ has canonical unitaries $u_g=\lambda_G(g)$
and canonical trace $\tau_G(x)=\langle x\delta_e,\delta_e\rangle$.
The map $x\mapsto\widehat x=x\delta_e$ extends to a unitary from
$L^2(\mathcal L(G))$ onto $\ell^2(G)$, with Fourier coefficients
$\widehat x(g)=\tau_G(xu_g^*)$.
For $H\le G$, the inclusion $\mathcal L(H)\subseteq\mathcal L(G)$ identifies
$\lambda_H(h)$ with $\lambda_G(h)$ for $h\in H$ and satisfies
$\tau_G|_{\mathcal L(H)}=\tau_H$. We denote both unitaries by $u_h$.
The conjugation representation $\pi_G$ of $G$ on $\ell^2(G)$ is given by
$\pi_G(s)\delta_g=\delta_{sgs^{-1}}$ for $s,g\in G$.
For $H\le G$, $s\in G$ and $x\in\mathcal L(G)$, the Fourier identification gives
\[
 \widehat{E_{\mathcal L(H)}(x)}=\mathbf 1_H\widehat x,\qquad
 \widehat{u_sxu_s^*}=\pi_G(s)\widehat x.
\]

For Thompson's group $F$, we use $\lambda =\lambda_{F}$, $\pi=\pi_F$,
$\mathcal P=\mathcal L(F')$ and $\mathcal M=\mathcal L(F)$.
Set
\[
 \Minner=\mathcal M'\cap \mathcal P^\omega,\qquad \Mtail=\mathcal P'\cap \mathcal M^\omega .
\]
The symbol $\tau$ denotes the canonical trace $\tau_F$ on $\mathcal M$,
its extension to $\mathcal M^\omega$, and the restrictions of these traces
to subalgebras.

An inclusion $\mathcal B\subseteq \mathcal S$ is \emph{irreducible} if $\mathcal B'\cap \mathcal S=\C1$.
To verify this for $\mathcal P\subseteq \mathcal M$, fix $g\in F\setminus\{e\}$. Choose a
standard dyadic interval $K\subseteq(0,1)$ with $K\cap g(K)=\emptyset$
and take $e\ne h\in F_K\subset F'$. For $j,k\in\Z$,
\[
 h^jgh^{-j}=h^kgh^{-k}
 \ \Longrightarrow\
 h^{j-k}=gh^{j-k}g^{-1}\in F_K\cap F_{g(K)}=\{e\}.
\]
Every nonidentity increasing homeomorphism of an interval has infinite
order, so $j=k$.
Thus every $g\ne e$ has infinite $F'$-conjugacy class.
For $x\in \mathcal P'\cap \mathcal M$, the vector $\widehat x\in\ell^2(F)$ is constant on
each such class, so $\widehat x(g)=0$ for $g\ne e$ and $\mathcal P'\cap \mathcal M=\C1$.
For every intermediate algebra $\mathcal P\subseteq \mathcal Q\subseteq \mathcal M$, we therefore
have $\mathcal Z(\mathcal Q)=\C1$. Since $\mathcal P$ is diffuse, $\mathcal Q$ is a $\mathrm{II}_1$ factor.

Given $x_1<\cdots<x_n$ and $y_1<\cdots<y_n$ in $\Z[1/2]\cap(0,1)$,
\[
 \exists\,g\in F'\qquad g(x_j)=y_j\quad(1\le j\le n).
\]
Indeed, in \cite[Lemma~4.2]{CFP96} one may adjoin common dyadic points
on either side of both tuples and take $g$ to be the identity beyond them.
Taking $n=2$ shows that $F'$ acts transitively on the family
$\mathscr{J}=\{[a,b]:a,b\in\Z[1/2],\ 0<a<b<1\}$.
If $I_i=[a_i,b_i]$ and $J_i=[c_i,d_i]$ are standard dyadic intervals in
$\mathscr{J}$ with $b_0<a_1$ and $d_0<c_1$, we may choose $g\in F'$ with
\[
 g((1-t)a_i+tb_i)=(1-t)c_i+td_i\qquad(0\le t\le1,\ i=0,1).
\]
It suffices to match the endpoints and interpolate linearly on each $I_i$,
since $|J_i|/|I_i|\in2^\Z$ (cf.~\cite[Lemmas~1.1 and~2.2]{KL26}).

\section{Irreducibility and relative commutants}\label{sec:fixed}

\subsection{Fourier localization}\label{sec:localization}

Let $\mathscr{E}$ be the family of finite subsets of $[0,1]$, including
$\varnothing$, with $F'$ acting by $gE=\{g(t):t\in E\}$. For
$I\subseteq[0,1]$, set $\mathscr{H}_I=\{E\in\mathscr{E}:E\cap I\ne\varnothing\}$.
A \emph{mean} on $\mathscr{E}$ is a positive linear functional $\mu$ on
$\ell^\infty(\mathscr{E})$ with $\mu(\mathbf 1)=1$.
The formula $\mu(\mathscr{A})=\mu(\mathbf 1_{\mathscr{A}})$ for
$\mathscr{A}\subseteq\mathscr{E}$ defines a finitely additive probability
measure. The mean is \emph{$F'$-invariant} if
$\mu(g\mathscr{A})=\mu(\mathscr{A})$ for all $g\in F'$ and
$\mathscr{A}\subseteq\mathscr{E}$, where $g\mathscr{A}=\{gE:E\in\mathscr{A}\}$.
Fix a real infinite-dimensional Hilbert space $\mathsf H$. Given a mean
$\mu$ on $\mathscr{E}$ and a bounded map $Y:\mathscr{E}\to\mathsf H$, define
the seminorm $\|Y\|_{2,\mu}$ by
$\|Y\|_{2,\mu}^2=\mu(E\mapsto\|Y(E)\|^2)$.

\begin{lemma}\label{lem:means}
If $\mu$ is an $F'$-invariant mean on $\mathscr{E}$, then
$\mu(\mathscr{H}_{[a,b]})=0$ for $0<a\le b<1$.
\end{lemma}

\begin{proof}
We follow the argument of Kim and Lodha~\cite[Section~2]{KL26}.
Let $s_0$ and $s_1$ map $[0,1]$ affinely onto $I_0=[1/8,1/4]$ and
$I_1=[3/4,7/8]$, respectively, by
\[
 s_0(t)=(1+t)/8,\qquad s_1(t)=(6+t)/8 \qquad (0\le t\le1).
\]
Let $W_{1,2}=\{0,1,00,01,10,11\}$ be the set of words of length one
or two on $\{0,1\}$, with $ij$ denoting the pair $(i,j)$. Set
$s_{ij}=s_i\circ s_j$ and $I_w=s_w([0,1])$ for $w\in W_{1,2}$.
For $E\in\mathscr{E}$, let $E_w=s_w^{-1}(E\cap I_w)$. Then $E_{ij}=(E_i)_j$.

Let $U$ be the closed unit ball of $\mathsf H$. Benyamini and Sternfeld
\cite{BS83} give a Lipschitz map $f_0:U\to U$ with
$\delta_0=\inf_{\xi\in U}\|f_0(\xi)-\xi\|>0$. For $0<t<1$, the map
$f=(1-t)\id+t f_0$ has displacement infimum $\delta=t\delta_0$
and $\operatorname{Lip}(f)\le 1+t(\operatorname{Lip}(f_0)-1)$.
Choose $t$ small enough that $\operatorname{Lip}(f)<\sqrt2$
(cf.~\cite[Theorem~2.1]{KL26}).

Define $c:\mathscr{E}\to U$ by induction on $|E|$, setting
\[
 c(E)=
 \begin{cases}
 f\bigl(\frac{c(E_0)+c(E_1)}{2}\bigr),&E_0,E_1\ne\varnothing,\\
 0,&\text{otherwise}.
 \end{cases}
\]
When $E_0$ and $E_1$ are nonempty, both have smaller cardinality than $E$
because $I_0$ and $I_1$ are disjoint.
Let $Y_w(E)=c(E_w)$ and $Z_i=(Y_{i0}+Y_{i1})/2$ for $i=0,1$.

Let $u,v\in W_{1,2}$ with $I_u\cap I_v=\varnothing$. Interchanging $u,v$
if necessary, assume $\max I_u<\min I_v$. Choose $g\in F'$ mapping $I_u,I_v$
affinely onto $I_0,I_1$, respectively. Then $g\circ s_u=s_0$ and
$g\circ s_v=s_1$, so $(gE)_0=E_u$ and $(gE)_1=E_v$. Thus
$Y_0(gE)=Y_u(E)$ and $Y_1(gE)=Y_v(E)$. Uniform approximation by simple
functions extends invariance of $\mu$ from sets to bounded functions, so
\[
\|Y_u-Y_v\|_{2,\mu}^2=\|Y_0-Y_1\|_{2,\mu}^2=:q.
\]
Expanding the squared norms and applying this identity gives
\[
 \|Z_0-Z_1\|_{2,\mu}^2
 =\frac14\sum_{j,k=0}^1\|Y_{0j}-Y_{1k}\|_{2,\mu}^2
 -\frac14\sum_{i=0}^1\|Y_{i0}-Y_{i1}\|_{2,\mu}^2=\frac{q}{2}.
\]

For $I,J\in\mathscr{J}$, choose $g\in F'$ with $gI=J$.
Since $g\mathscr{H}_I=\mathscr{H}_J$, all $\mu(\mathscr{H}_I)$ have the same
value $p$. The convex hull $K$ of $I\cup J$ belongs to $\mathscr{J}$.
Thus $\mathscr{H}_I,\mathscr{H}_J\subseteq \mathscr{H}_K$ and $\mu(\mathscr{H}_K)=p$,
which gives $\mu(\mathscr{H}_I\triangle \mathscr{H}_J)=0$.
For $i=0,1$, set $\mathscr{A}_i=\mathscr{H}_{I_{i0}}\cap \mathscr{H}_{I_{i1}}$.
The recursion for $c(E_i)$ gives
$Y_i=\mathbf 1_{\mathscr{A}_i}f(Z_i)$.
Since the four sets $\mathscr{H}_{I_{ij}}$ agree modulo $\mu$-null sets,
$\mu(\mathscr{A}_0\triangle \mathscr{A}_1)=0$ and $\mu(\mathscr{A}_1)=p$. Consequently,
\[
 q=\|\mathbf 1_{\mathscr{A}_1}(f(Z_0)-f(Z_1))\|_{2,\mu}^2
 \le\operatorname{Lip}(f)^2\|Z_0-Z_1\|_{2,\mu}^2
 =\operatorname{Lip}(f)^2\frac{q}{2}.
\]
Since $\operatorname{Lip}(f)<\sqrt2$, we have $q=0$. On $\mathscr{A}_1$,
$\|Y_1-Z_1\|=\|f(Z_1)-Z_1\|\ge\delta$. Hence
\[
 \delta\sqrt p\le\|Y_1-Z_1\|_{2,\mu}
 \le\frac12\sum_{j=0}^1\|Y_1-Y_{0j}\|_{2,\mu}+\|Z_0-Z_1\|_{2,\mu}=0.
\]
Thus $p=0$.
Every closed interval $J\subset(0,1)$ lies in some
$K\in\mathscr{J}$ by density of the dyadic rationals, so $\mu(\mathscr{H}_J)\le\mu(\mathscr{H}_K)=0$.
\end{proof}

Lemma~\ref{lem:means} also yields nonamenability of $F'$, and hence of $F$.
Indeed, if $F'$ were amenable, the semidirect product
$(\mathscr E,\triangle)\rtimes F'$ would be amenable since
$(\mathscr E,\triangle)$ is abelian. Its action on $\mathscr E$ given by
$(A,g)\cdot E=A\triangle gE$ would then admit an invariant mean $\mu$,
obtained by pushing a left-invariant mean forward along the orbit map of
$\varnothing$. For any $t\in(0,1)$, the element $(\{t\},e)$ interchanges
$\mathscr H_{[t,t]}$ and its complement, so $\mu(\mathscr H_{[t,t]})=1/2$.
The mean is $F'$-invariant, contradicting Lemma~\ref{lem:means}.

\begin{proposition}\label{prop:local}
For any $J\in\mathscr{J}$, there is a finite set $S_J\subset F'$ and
a constant $C_J>0$ such that
\begin{equation}\label{eq:local}
 \|\mathbf 1_{F\setminus K_J}\xi\|_2
 \le C_J\sum_{s\in S_J}\|\pi(s)\xi-\xi\|_2
 \qquad(\xi\in\ell^2(F)).
\end{equation}
\end{proposition}

\begin{proof}
For $g\in F$, let $U_g=\{t\in[0,1]:g(t)\ne t\}$.
Since $t\mapsto g(t)-t$ is piecewise affine with finitely many pieces, $U_g$ is a
finite union of intervals. Its boundary $\partial U_g$ in $[0,1]$ therefore
belongs to $\mathscr{E}$. For $I\in\mathscr{J}$, let
$D_I=\{g\in F:\partial U_g\cap I\ne\varnothing\}$.

Fix $J=[a,b]\in\mathscr{J}$. We claim that for some finite $S\subset F'$
and $C>0$,
\begin{equation}\label{eq:local2}
 \|\mathbf 1_{D_J}\xi\|_2
 \le C\sum_{s\in S}\|\pi(s)\xi-\xi\|_2\qquad(\xi\in\ell^2(F)).
\end{equation}
Suppose the claim fails. Since $F'$ is countable, it is the union of an
increasing sequence $(S_n)_{n\ge1}$ of finite sets.
For $n\ge1$, choose $\xi_n\in\ell^2(F)$ such that
\[
 \|\mathbf 1_{D_J}\xi_n\|_2
 >n\sum_{s\in S_n}\|\pi(s)\xi_n-\xi_n\|_2 .
\]
Set $\eta_n=\xi_n/\|\mathbf 1_{D_J}\xi_n\|_2$, so that
$\|\mathbf 1_{D_J}\eta_n\|_2=1$. For each fixed $s\in F'$,
$\|\pi(s)\eta_n-\eta_n\|_2<1/n$ for all sufficiently large $n$.
Given $I\in\mathscr{J}$, choose $t\in F'$ with $tJ=I$.
Since $\partial U_{tgt^{-1}}=t(\partial U_g)$, we have $tD_Jt^{-1}=D_I$.
Hence $\|\mathbf 1_{D_I}\pi(t)\eta_n\|_2=\|\mathbf 1_{D_J}\eta_n\|_2=1$,
and $\|\mathbf 1_{D_I}\eta_n\|_2\to1$.

Fix $s\in F'$ and choose $K\in\mathscr{J}$ containing $J\cup sJ$.
For $I\in\{J,sJ\}$, we have $D_I\subseteq D_K$, whence
\[
 \|\mathbf 1_{D_K\setminus D_I}\eta_n\|_2^2
 =\|\mathbf 1_{D_K}\eta_n\|_2^2-\|\mathbf 1_{D_I}\eta_n\|_2^2
 \longrightarrow0 .
\]
Thus $\|(\mathbf 1_{D_{sJ}}-\mathbf 1_{D_J})\eta_n\|_2\to0$.
For the unit vectors $\zeta_n=\mathbf 1_{D_J}\eta_n$, the identity
$\pi(s)\zeta_n=\mathbf 1_{D_{sJ}}\pi(s)\eta_n$ now gives
$\|\pi(s)\zeta_n-\zeta_n\|_2\to0$.

Define a mean on $\mathscr{E}$ by
\[
 \mu(f)=\lim_{n\to\omega}\sum_{g\in F} f(\partial U_g)\,|\zeta_n(g)|^2
 \qquad(f\in\ell^\infty(\mathscr{E})).
\]
For $s\in F'$ we have
\[
 \bigl\|\,|\pi(s)\zeta_n|^2-|\zeta_n|^2\,\bigr\|_1
 \le 2\|\pi(s)\zeta_n-\zeta_n\|_2\longrightarrow0 .
\]
As $\partial U_{sgs^{-1}}=s(\partial U_g)$, this implies that $\mu$ is
$F'$-invariant. The unit vectors $\zeta_n$ are supported on
$D_J=\{g:\partial U_g\in \mathscr{H}_J\}$, so $\mu(\mathscr{H}_J)=1$, contrary to
Lemma~\ref{lem:means}.

Fix a standard dyadic interval $I\subseteq(a,b)$, so $F_I\subseteq F'$.
Take $g\in F\setminus(K_J\cup D_J)$. Then $J\cap U_g\ne\varnothing$ and
$J\cap\partial U_g=\varnothing$, so $J\subseteq U_g$ by connectedness.

We claim that the orbit map $b_g:F_I\to O_g=\{hgh^{-1}:h\in F_I\}$,
$b_g(h)=hgh^{-1}$, is bijective. It suffices to show that the stabilizer
of $g$ is trivial. If $e\ne h\in F_I$ commuted with $g$, then $g(U_h)=U_h$.
Since $U_h$ is a nonempty subset of the closed interval $I$,
$c=\inf U_h$ belongs to $I$. As $g$ is increasing and continuous, $g(c)=\inf g(U_h)=c$,
contrary to $I\subseteq J\subseteq U_g$. Moreover,
$b_g(sh)=s\,b_g(h)\,s^{-1}$ for $s,h\in F_I$, so $b_g$ intertwines
left translation with conjugation.

By the nonamenability of $F_I\cong F$ established after Lemma~\ref{lem:means},
we may choose a finite set $T\subset F_I$ and $\kappa>0$ such that
\[
 \kappa\|\eta\|_2^2\le\sum_{s\in T}\|\lambda_{F_I}(s)\eta-\eta\|_2^2
 \qquad(\eta\in\ell^2(F_I)).
\]
Transporting this inequality along $b_g$ gives
\[
 \kappa\|\eta\|_2^2\le\sum_{s\in T}\|\pi(s)\eta-\eta\|_2^2
 \qquad(\eta\in\ell^2(O_g)).
\]
Since $hJ=J$ for $h\in F_I$, conjugation by $F_I$
preserves both $K_J$ and $D_J$. The distinct orbits $O_g$ therefore
partition $F\setminus(K_J\cup D_J)$. For $\xi\in\ell^2(F)$, applying
the estimate to $\mathbf 1_{O_g}\xi$ and summing over these orbits gives
\[
 \kappa\|\mathbf 1_{F\setminus(K_J\cup D_J)}\xi\|_2^2
 \le\sum_{s\in T}\|\pi(s)\xi-\xi\|_2^2 .
\]
On $D_J\setminus K_J$ the restriction norm is bounded by
$\|\mathbf 1_{D_J}\xi\|_2$. Combining \eqref{eq:local2} with the last
estimate yields \eqref{eq:local} with $S_J=S\cup T$ and
$C_J=C+\kappa^{-1/2}$.
\end{proof}

For $m\ge2$, set $J_m=[2^{-m},1-2^{-m}]$ and $\mathcal P_m=\mathcal L(K_{J_m})$.
For $z\in\mathcal M$, we have
$\widehat{E_{\mathcal P_m}(z)}=\mathbf 1_{K_{J_m}}\widehat z$.
Since $u_szu_s^*-z=[u_s,z]u_s^*$,
applying \eqref{eq:local} to $\widehat z$ with $J=J_m$ gives
\[
 \|z-E_{\mathcal P_m}(z)\|_2
 \le C_{J_m}\sum_{s\in S_{J_m}}\|[u_s,z]\|_2.
\]

Choose $a\in F$ with $\chi_0(a)=1$. By \eqref{eq:slopes}, $a'(0+)=1/2$,
so $a(t)=t/2$ near $0$. Set
\[
 a_0(t)=
 \begin{cases}
   \frac14 a(4t),&0\le t\le 1/4,\\
   t,&1/4<t\le1,
 \end{cases}
 \qquad a_1(t)=1-a_0(1-t).
\]
The elements $a_0$ and $a_1$ have disjoint supports and commute.
Fix $m_0\ge2$ so that
$a_0(t)=t/2$ on $[0,2^{-m_0}]$. Then $a_1(t)=(1+t)/2$ on
$[1-2^{-m_0},1]$.

\begin{corollary}\label{cor:linear}
Let $S$ be a finite generating set for $F$. For $m\ge2$, let $C_m(S)$ be
the least constant satisfying
\[
 \|x-E_{\mathcal P_m}(x)\|_2
 \le C_m(S)\max_{s\in S}\|[u_s,x]\|_2\qquad(x\in \mathcal M).
\]
There are constants $c_S,C_S>0$ such that
$c_Sm\le C_m(S)\le C_Sm$ for all $m\ge2$.
\end{corollary}

\begin{proof}
For $m\ge m_0$, the element
$t_m=a_0^{m-m_0}a_1^{m-m_0}$ sends the endpoints of $J_{m_0}$ to
$2^{-m}$ and $1-2^{-m}$, respectively. Thus $t_mJ_{m_0}=J_m$ and
$t_mK_{J_{m_0}}t_m^{-1}=K_{J_m}$.

For $x\in \mathcal M$, let $y=u_{t_m}^*xu_{t_m}$. Since
$\mathcal P_m=u_{t_m}\mathcal P_{m_0}u_{t_m}^*$, the operator form of \eqref{eq:local}
at $m_0$ gives
\begin{align*}
 \|x-E_{\mathcal P_m}(x)\|_2
 &=\|y-E_{\mathcal P_{m_0}}(y)\|_2\le C_{J_{m_0}}\sum_{h\in S_{J_{m_0}}}\|[u_h,y]\|_2\\
 &= C_{J_{m_0}}\sum_{h\in S_{J_{m_0}}}\|[u_{t_m h t_m^{-1}},x]\|_2 .
\end{align*}
For $g\in F$, we have
$\|[u_g,x]\|_2\le\ell_S(g)\max_{s\in S}\|[u_s,x]\|_2$,
where $\ell_S(g)$ is the word length of $g$ with respect to $S\cup S^{-1}$.
Hence
\[
 C_m(S)\le C_{J_{m_0}}\sum_{h\in S_{J_{m_0}}}\ell_S(t_m h t_m^{-1})
 \le C_{J_{m_0}}\sum_{h\in S_{J_{m_0}}}\bigl(2\ell_S(t_m)+\ell_S(h)\bigr).
\]
Since $\ell_S(t_m)\le(m-m_0)(\ell_S(a_0)+\ell_S(a_1))$, this gives
the upper bound for $m\ge m_0$. For $2\le m<m_0$, we have
$\mathcal P_{m_0}\subseteq \mathcal P_m$ and hence $C_m(S)\le C_{m_0}(S)$.

For $s\in S$, let $d_s=\chi_0(s)$ and $D=\max_{s\in S}|d_s|$.
Since $S$ generates $F$ and $\chi_0(F)=\Z$, we have $D\ge1$.
Choose an integer $k_0>D+1$
such that $s(t)=2^{-d_s}t$ on $[0,2^{-k_0}]$ for all $s\in S$.
For $k\ge1$, set $\rho_k(t)=2^{-k-1}(1+t)$ on $[0,1]$. Fix $e\ne h\in F$
and let $h_k=\rho_k h\rho_k^{-1}$ on $\rho_k([0,1])$, extended by the
identity elsewhere. For $s\in S$ and $k\ge k_0$,
$s\circ\rho_k=2^{-d_s}\rho_k=\rho_{k+d_s}$, so $sh_ks^{-1}=h_{k+d_s}$.

For $m>k_0$, set $\theta=\pi/(m-k_0+1)$. Let
$\xi=(\xi_k)_{k\in\Z}\in\ell^2(\Z)$ be supported on
$\{k_0,\ldots,m-1\}$ with
\[
 \xi_{k_0+j-1}=\sqrt{\frac{2}{m-k_0+1}}\sin(j\theta)\qquad(1\le j\le m-k_0).
\]
Set
\[
 x_m=\sum_{k=k_0}^{m-1}\xi_k u_{h_k}.
\]
For $k_0\le k<m$, the intervals $\rho_k([0,1])$ lie in $J_m$ and have
disjoint interiors. Thus the $h_k$ are distinct and lie outside $K_{J_m}$,
so $\|x_m\|_2=\|\xi\|_2=1$ and $E_{\mathcal P_m}(x_m)=0$.
The bilateral shift acts by $(\lambda_{\Z}(1)\xi)_k=\xi_{k-1}$.
Since $\xi_{k_0-1}=\xi_m=0$, the identity
$\xi_{k-1}+\xi_{k+1}=2\cos(\theta)\xi_k$ for $k_0\le k<m$
gives $\langle\lambda_{\Z}(1)\xi,\xi\rangle=\cos\theta$.
Using $sh_ks^{-1}=h_{k+d_s}$ and orthonormality of the $u_{h_j}$, we obtain
for each $s\in S$
\begin{align*}
 \|[u_s,x_m]\|_2
 &=\|\lambda_{\Z}(d_s)\xi-\xi\|_2\\
 &\le |d_s|\,\|\lambda_{\Z}(1)\xi-\xi\|_2
 =2|d_s|\sin(\theta/2)\le\frac{\pi D}{m-k_0+1}.
\end{align*}
In particular, $C_m(S)\ge(m-k_0+1)/(\pi D)\ge m/(2\pi D)$ for
$m\ge2k_0$. For $2\le m<2k_0$, take $g\notin K_{J_m}$. Then
$E_{\mathcal P_m}(u_g)=0$ and $\max_{s\in S}\|[u_s,u_g]\|_2\le2$, so
$C_m(S)\ge1/2\ge m/(4k_0)$.
\end{proof}

The linear bound concerns a fixed generating set of $F$. To identify
$\mathcal P'\cap\mathcal M^\omega$, we use the finite sets in $F'$ from
Proposition~\ref{prop:local}.

Recall that $J_m=[2^{-m},1-2^{-m}]$ and $\mathcal P_m=\mathcal L(K_{J_m})$ for $m\ge2$.
Since $J_m\subseteq J_{m+1}$, we have $\mathcal P_{m+1}\subseteq \mathcal P_m$. Moreover,
$K_{J_m}=F_{[0,2^{-m}]}\times F_{[1-2^{-m},1]}\cong F\times F$, so
$\mathcal P_m\cong \mathcal M\vtensor \mathcal M$. For $x=(x_n)_\omega\in \mathcal P'\cap \mathcal M^\omega$, we have
$\lim_{n\to\omega}\|[u_s,x_n]\|_2=0$ for every $s\in F'$.
Applying the operator form of \eqref{eq:local} with the finite set
$S_{J_m}\subset F'$ gives $\lim_{n\to\omega}\|x_n-E_{\mathcal P_m}(x_n)\|_2=0$. Thus $x\in \mathcal P_m^\omega$
for every $m$. Conversely, each $s\in F'$ fixes a neighborhood of both
endpoints, so $u_s$ commutes with $\mathcal P_m$ for all sufficiently large $m$.
Since the $u_s$, $s\in F'$, generate $\mathcal P$, we obtain
\begin{equation}\label{eq:A}
 \Mtail=\mathcal P'\cap \mathcal M^\omega=\bigcap_{m\ge2}\mathcal P_m^\omega.
\end{equation}

\begin{remark*}
For $\varepsilon=0,1$, let $\alpha_\varepsilon=\Ad(u_{a_\varepsilon})$ on $\mathcal M$
and extend it coordinatewise to $\mathcal M^\omega$. Since $F'$ is normal
in $F$, conjugation by $F$ preserves $\Mtail=\mathcal P'\cap \mathcal M^\omega$, and
$F'$ acts trivially on $\Mtail$. As $\chi(a_0)=(1,0)$ and $\chi(a_1)=(0,1)$,
the cosets of $a_0,a_1$ generate $F/F'$. Hence
\begin{equation}\label{eq:fixed}
 \mathcal M_\omega=\Mtail^{\langle\alpha_0,\alpha_1\rangle}.
\end{equation}
For $m\ge m_0$, $a_0$ maps $[0,2^{-m}]$ affinely onto
$[0,2^{-(m+1)}]$ and fixes $[1-2^{-m},1]$ pointwise.
Its reflection $a_1$ fixes $[0,2^{-m}]$ pointwise and maps
$[1-2^{-m},1]$ onto $[1-2^{-(m+1)},1]$. Thus $a_\varepsilon J_m\supseteq J_m$
and $a_\varepsilon K_{J_m}a_\varepsilon^{-1}=K_{a_\varepsilon J_m}\subseteq K_{J_m}$,
so $\alpha_\varepsilon(\mathcal P_m)\subseteq\mathcal P_m$ for $\varepsilon=0,1$.
\end{remark*}

\subsection{Irreducibility}

We use $\varepsilon\in\{0,1\}$ to index the endpoints. For $k\ge1$, let
$I_k^0=[2^{-k-1},2^{-k}]$ and $I_k^1=[1-2^{-k},1-2^{-k-1}]$.
Since $I_k^\varepsilon\subseteq(0,1)$, we have
$F_{I_k^\varepsilon}\subseteq F'$ and $\mathcal L(F_{I_k^\varepsilon})\subseteq\mathcal P$.
The restriction of $\tau$ to $\mathcal L(F_{I_k^\varepsilon})$ is its
canonical trace.

\begin{lemma}\label{lem:endpoint-labels}
There are commuting positive contractions $T_k^\varepsilon\in \mathcal L(F_{I_k^\varepsilon})$
for $k\ge1$ such that for any distinct index pairs
$(\varepsilon_1,k_1),\ldots,(\varepsilon_r,k_r)$ and bounded Borel functions
$f_1,\ldots,f_r$ on $[0,1]$,
\[
 \tau\!\left(\prod_{j=1}^r f_j(T_{k_j}^{\varepsilon_j})\right)
 =\prod_{j=1}^r\int_0^1 f_j(t)\,dt .
\]
\begin{enumerate}
\item For all sufficiently large $k$,
\begin{equation}\label{eq:labels}
 \alpha_\varepsilon(T_k^\varepsilon)=T_{k+1}^\varepsilon,\qquad
 \alpha_{1-\varepsilon}(T_k^\varepsilon)=T_k^\varepsilon.
\end{equation}
\item For any nonempty finite $W\subset\N$, the projections
\[
 e^\varepsilon_{W,k}=\prod_{j\in W\setminus\{k\}}
       \mathbf 1_{(0,\infty)}(T_j^\varepsilon-T_k^\varepsilon)\qquad(k\in W)
\]
are pairwise orthogonal and sum to $1$, and $\tau(e^\varepsilon_{W,k})=|W|^{-1}$.
For $W=\{k\}$, the product is empty and equals $1$.
\item For two such sets $W,W'$, the projection
$p^\varepsilon_{W,W'}=\sum_{k\in W\cap W'}e^\varepsilon_{W,k}e^\varepsilon_{W',k}$ satisfies
\begin{equation}\label{eq:mismatch}
 \tau(1-p^\varepsilon_{W,W'})=\frac{|W\triangle W'|}{|W\cup W'|}.
\end{equation}
\end{enumerate}
\end{lemma}

\begin{proof}
We use affine versions of the Haar coordinates of Bruce and
Geffen~\cite[Lemmas~4.3--4.4]{BG26}.
Fix $e\ne h\in F$, and let $h_k^0$ be its affine copy on $I_k^0$.
For the reflection $s(t)=1-t$, set $h_k^1=s h_k^0 s^{-1}$.
For $n\in\Z\setminus\{0\}$, infinite order gives $(h_k^\varepsilon)^n\ne e$,
so $\tau(u_{h_k^\varepsilon}^n)=\tau(u_{(h_k^\varepsilon)^n})=0$. Thus the spectral
measure of $u_{h_k^\varepsilon}$ with respect to $\tau$ is normalized Haar measure on $\mathbb T$.
Define $\varphi(e^{2\pi it})=t$ for $0\le t<1$ and let
$T_k^\varepsilon=\varphi(u_{h_k^\varepsilon})$. Then
$\tau(f(T_k^\varepsilon))=\int_0^1 f(t)\,dt$ for each bounded Borel function $f$.
The subgroups $F_{I_k^\varepsilon}$ fix the complements of their respective
intervals, whose interiors are disjoint. Any finite collection of these
subgroups therefore generates their direct product. Its group trace is
the product trace, which gives the stated trace identity.
For sufficiently large $k$, $a_\varepsilon$ carries $I_k^\varepsilon$ affinely onto
$I_{k+1}^\varepsilon$ and fixes $I_k^{1-\varepsilon}$ pointwise. Hence
\[
 a_\varepsilon h_k^\varepsilon a_\varepsilon^{-1}=h_{k+1}^\varepsilon,\qquad
 a_\varepsilon h_k^{1-\varepsilon}a_\varepsilon^{-1}=h_k^{1-\varepsilon}.
\]
Applying $\varphi$ to the corresponding group unitaries gives \eqref{eq:labels}.

For fixed $\varepsilon$ and $W$, joint functional calculus and the trace identity
give a trace-preserving isomorphism from $L^\infty([0,1]^W)$ with
Lebesgue integration onto $W^*(T_k^\varepsilon:k\in W)$, sending the $k$th
coordinate function to $T_k^\varepsilon$. Under this identification, $e^\varepsilon_{W,k}$
is the indicator of $\{t:t_k<t_j\text{ for every }j\in W\setminus\{k\}\}$.
Since the diagonals $t_j=t_k$ for $j\ne k$ have measure zero, these
projections are pairwise orthogonal and sum to $1$.
By permutation symmetry, the projections all have trace $|W|^{-1}$.
Finally, for $k\in W\cap W'$,
\[
 e^\varepsilon_{W,k} e^\varepsilon_{W',k}=e^\varepsilon_{W\cup W',k} .
\]
Taking traces and summing over $W\cap W'$ gives \eqref{eq:mismatch}.
\end{proof}

\begin{remark*}
For a nonempty finite set $W\subset\N$ and $t\in\Z$, let $W+t=\{k+t:k\in W\}$.
If \eqref{eq:labels} holds for every $j\in W$, functional calculus gives
\[
 \alpha_\varepsilon(e^\varepsilon_{W,k-1})=e^\varepsilon_{W+1,k}
 \quad(k\in W+1),\qquad
 \alpha_{1-\varepsilon}(e^\varepsilon_{W,k})=e^\varepsilon_{W,k}
 \quad(k\in W).
\]
\end{remark*}

\begin{proposition}\label{prop:irr}
For every contraction $x\in\Mtail$ there exists $z\in \mathrm U(\Minner)$
such that
\[
 \|[x,z]\|_2^2\ge 2\|x-\tau(x)1\|_2^2 .
\]
In particular, $\Minner'\cap\Mtail=\C1$.
\end{proposition}

\begin{proof}
Choose contractions $b_n\in\mathcal M$ such that $x=(b_n)_\omega$.
For $k\ge1$, set
\[
 A_k=\{n\ge k:\|b_n-E_{\mathcal P_{4k}}(b_n)\|_2\le1/k\}.
\]
By \eqref{eq:A}, $x\in\mathcal P_{4k}^\omega$ for every $k\ge1$, so $A_k\in\omega$.
The algebras $\mathcal P_{4k}$ decrease with $k$, so $A_{k+1}\subseteq A_k$.
Since $E_{\mathcal P_4}$ is a projection on $L^2(\mathcal M)$, $A_1=\N$.
Also, $\bigcap_{k\ge1}A_k=\varnothing$ because $n\ge k$ for $n\in A_k$.

Define $l_n=k$ when $n\in A_k\setminus A_{k+1}$.
Then $\{n:l_n\ge k\}=A_k\in\omega$ for any $k$, so $\lim_{n\to\omega}l_n=\infty$.
Since $n\in A_{l_n}$, the contractions $x_n=E_{\mathcal P_{4l_n}}(b_n)$ in
$\mathcal P_{4l_n}$ satisfy $\|b_n-x_n\|_2\le1/l_n$.
Thus $x=(x_n)_\omega$.

Take $d\ge m_0$ so that \eqref{eq:labels} holds for every $k\ge d$.
On $[0,2^{-d}]$ we have $a_0(t)=t/2$ and $a_1(t)=t$.
On $[1-2^{-d},1]$ we have $a_0(t)=t$ and $a_1(t)=(1+t)/2$.

Fix $n\in A_d$. For $1\le i,j\le l_n$, we have $4l_n-i,4l_n-j\ge3l_n\ge d$,
and
\[
 \begin{aligned}
 (a_0^{-i}a_1^{-j})([0,2^{-4l_n}])
   &=[0,2^{i-4l_n}]\subseteq[0,2^{-3l_n}],\\
 (a_0^{-i}a_1^{-j})([1-2^{-4l_n},1])
   &=[1-2^{j-4l_n},1]\subseteq[1-2^{-3l_n},1],
 \end{aligned}
\]
hence,
\[
 X_{ij}:=\alpha_0^{-i}\alpha_1^{-j}(x_n)\in\mathcal P_{3l_n}.
\]
$X_{ij}$ is unitarily conjugate to $x_n$, so $\tau(X_{ij})=\tau(x_n)$.
Set
\[
 \xi=(X_{ij}-\tau(x_n)1)_{i,j}\in
 \bigoplus_{i,j=1}^{l_n}(L^2(\mathcal P_{3l_n})\ominus\C1).
\]
Equip this direct sum with the norm
$\|(\eta_{ij})\|_{\oplus}^2=l_n^{-2}\sum_{i,j}\|\eta_{ij}\|_2^2$
and write $\langle\cdot,\cdot\rangle_{\oplus}$ for its inner product.
Then $\|\xi\|_{\oplus}=\|x_n-\tau(x_n)1\|_2$.

Let $H_n=F'\cap K_{J_{3l_n}}$ act on $K_{J_{3l_n}}$ by conjugation.
The induced unitary representation on the trace-zero direct sum is given by
$\pi_n(h)(\eta_{ij})=(u_h\eta_{ij}u_h^*)_{i,j}$.
Under $K_{J_{3l_n}}\cong F\times F$, the subgroup
$[K_{J_{3l_n}},K_{J_{3l_n}}]\subseteq H_n$ corresponds to $F'\times F'$.
Every element of $F\setminus\{e\}$ has an infinite $F'$-conjugacy class.
Thus every $H_n$-orbit in $K_{J_{3l_n}}\setminus\{e\}$ is infinite.
The fixed subspace in $\ell^2(K_{J_{3l_n}})$ is therefore $\C\delta_e$,
which corresponds to $\C1$ in $L^2(\mathcal P_{3l_n})$.

Thus the trace-zero direct sum has no nonzero $H_n$-fixed vector.
The unique vector of least norm in the closed convex hull of $\pi_n(H_n)\xi$
is fixed by $\pi_n(H_n)$, so it is $0$.

Choose a finite convex combination
of orbit vectors whose inner product with $\xi$ has real part less than
$1/(2n)$.
At least one of its terms $\pi_n(h_n)\xi$ satisfies
$\operatorname{Re}\langle\pi_n(h_n)\xi,\xi\rangle_{\oplus}\le1/(2n)$. Hence
\begin{equation}\label{eq:averaged-gap}
 \begin{aligned}
 \frac1{l_n^2}\sum_{i,j=1}^{l_n}\|[X_{ij},u_{h_n}]\|_2^2
 &=\|\pi_n(h_n)\xi-\xi\|_{\oplus}^2\\
 &=2\|\xi\|_{\oplus}^2-2\operatorname{Re}\langle\pi_n(h_n)\xi,\xi\rangle_{\oplus}\\
 &\ge 2\|x_n-\tau(x_n)1\|_2^2-1/n .
 \end{aligned}
\end{equation}

Set $W=\{l_n+1,\ldots,2l_n\}$.
Since $l_n\ge d\ge2$, the following hold for $j\in W\cup(W+1)$ and
$\varepsilon=0,1$.
\begin{enumerate}
 \item The bound $l_n+1\le j$ gives
 $F_{I_j^\varepsilon}\subseteq K_{J_{l_n+1}}\cap F'$.
 Thus the projections $e^\varepsilon_{W,k}$ of Lemma~\ref{lem:endpoint-labels}
 belong to $\mathcal P_{l_n+1}\cap\mathcal P$ for $k\in W$.
 \item The bound $j+1\le 2l_n+2\le3l_n$ gives
 $I_j^\varepsilon\subseteq J_{3l_n}$, so $K_{J_{3l_n}}$ fixes
 $I_j^\varepsilon$ pointwise.
\end{enumerate}

The intervals $I_j^\varepsilon$ have pairwise disjoint interiors, so the groups
$F_{I_j^\varepsilon}$ and $K_{J_{3l_n}}$ generate a direct product.
Thus $e^0_{W,k}e^1_{W,l}$ commutes with $\mathcal P_{3l_n}$, and the product trace gives
\[
 \tau(e^0_{W,k}e^1_{W,l} b)=|W|^{-2}\tau(b)=l_n^{-2}\tau(b)
 \qquad(k,l\in W,\ b\in\mathcal P_{3l_n}).
\]
For $h\in H_n$, set
\begin{equation}\label{eq:z}
 z_n(h)=\sum_{k,l\in W}e^0_{W,k}e^1_{W,l}\,\alpha_0^{k-l_n}\alpha_1^{l-l_n}(u_h).
\end{equation}
Since $\alpha_\varepsilon(\mathcal P_{3l_n})\subseteq\mathcal P_{3l_n}$ and
$F'$ is normal in $F$, the translates of $u_h$ in \eqref{eq:z}
lie in $\mathcal P_{3l_n}\cap\mathcal P$.
They commute with the partition of unity $(e^0_{W,k}e^1_{W,l})_{k,l\in W}$,
so $z_n(h)$ is a unitary in $\mathcal P_{l_n+1}\cap\mathcal P$.

For $h\in H_n$ and $\varepsilon=0,1$, the shift formulas following
Lemma~\ref{lem:endpoint-labels} give
\[
p^\varepsilon_{W,W+1}\,\alpha_\varepsilon(z_n(h))
 =\sum_{\substack{k\in W\cap(W+1)\\ l\in W}}
 e^\varepsilon_{W,k}e^\varepsilon_{W+1,k}e^{1-\varepsilon}_{W,l}\,
 \alpha_\varepsilon^{k-l_n}\alpha_{1-\varepsilon}^{l-l_n}(u_h)
 =p^\varepsilon_{W,W+1}\,z_n(h).
\]
The difference $\alpha_\varepsilon(z_n(h))-z_n(h)$ is left supported on
$1-p^\varepsilon_{W,W+1}$ and has operator norm at most $2$. Thus
\eqref{eq:mismatch} gives
\[
 \|\alpha_\varepsilon(z_n(h))-z_n(h)\|_2^2
 \le 4\tau(1-p^\varepsilon_{W,W+1})=\frac8{l_n+1}.
\]

Take $z_n=z_n(h_n)$. Orthogonality, the product trace and the inverse
shifts give, using \eqref{eq:averaged-gap},
\begin{align*}
 \|[x_n,z_n]\|_2^2
 &=\frac1{l_n^2}\sum_{k,l\in W}
   \|[x_n,\alpha_0^{k-l_n}\alpha_1^{l-l_n}(u_{h_n})]\|_2^2\\
 &=\frac1{l_n^2}\sum_{i,j=1}^{l_n}\|[X_{ij},u_{h_n}]\|_2^2
 \ge 2\|x_n-\tau(x_n)1\|_2^2-1/n.
\end{align*}

Set $z_n=1$ for $n\notin A_d$. By \eqref{eq:A} and $\lim_{n\to\omega}l_n=\infty$,
we have $z=(z_n)_\omega\in\Mtail\cap\mathcal P^\omega$.
Both shifts fix $z$ by the shift estimate, so \eqref{eq:fixed} gives $z\in\Minner$.
Taking the ultralimit of the lower bound for $\|[x_n,z_n]\|_2^2$ on $A_d$ gives
$\|[x,z]\|_2^2\ge 2\|x-\tau(x)1\|_2^2$. Every contraction in
$\Minner'\cap\Mtail$ is therefore scalar, and scaling gives
$\Minner'\cap\Mtail=\C1$.
\end{proof}

\begin{proof}[Proof of Theorem~\ref{thm:main}(1)]
Since $I_n^0\subseteq[0,2^{-n}]$, we have $T_n^0\in\mathcal P_n\cap\mathcal P$ for $n\ge2$.
The algebras $\mathcal P_m$ decrease with $m$, so \eqref{eq:A} gives
$T=(T_n^0)_\omega\in\Mtail\cap\mathcal P^\omega$. By \eqref{eq:labels} and the product trace,
\[
 \|\alpha_0(T)-T\|_2^2
  =\int_0^1\!\int_0^1(s-t)^2\,ds\,dt=\frac16 .
\]
By \eqref{eq:fixed}, $T\in\mathcal P_\omega\setminus\mathcal M_\omega$.
Thus $\Minner\subsetneq\mathcal P_\omega$ and $\mathcal M_\omega\subsetneq\Mtail$.
These strict inclusions also follow from Jolissaint's central freeness
result \cite[p.~1103, remark following Corollary~2.7]{Jol98}.
The trace on $\mathcal M^\omega$ restricts to a faithful normal tracial state
on $\Minner$ and $\Mtail$. Their centers lie in $\Minner'\cap\Mtail=\C1$,
so both are finite factors. A finite factor is either a matrix algebra or of
type $\mathrm{II}_1$. If $\Minner$ were a matrix algebra, its matrix units would
give $\Mtail=\Minner\vee(\Minner'\cap\Mtail)=\Minner$, contrary to
$\Minner\subseteq \mathcal M_\omega\subsetneq\Mtail$. Thus $\Minner$ is a
$\mathrm{II}_1$ factor, and so is the finite factor $\Mtail$ containing it.

For every intermediate $\mathcal P\subseteq \mathcal Q\subseteq \mathcal M$, we
have $\Minner\subseteq \mathcal Q_\omega\subseteq\Mtail$ and
$\mathcal Z(\mathcal Q_\omega)\subseteq\Minner'\cap\Mtail=\C1$.
The finite factor $\mathcal Q_\omega$ contains $\Minner$ and hence is of
type $\mathrm{II}_1$.
\end{proof}

The constant $2$ in Proposition~\ref{prop:irr} is optimal. For $0<t<1$,
choose a projection $p\in\Mtail$ with $\tau(p)=t$. For every
$z\in \mathrm U(\Minner)$ we have
\[
 \|[p,z]\|_2^2=2t-2\|pzp\|_2^2\le 2t,\qquad
 \|p-t1\|_2^2=t(1-t).
\]
Thus any uniform constant $c$ in the proposition satisfies
$c\le 2/(1-t)$.
Letting $t\rightarrow0$ gives $c\le2$.

\begin{remark}
A McDuff $\mathrm{II}_1$ factor $\mathcal S$ is \emph{uniformly super McDuff}
if for each integer $n\ge1$ there is an integer $m\ge1$ with the following
property \cite[Definition~3.3]{GJKEP25}.
For any set $X$ of contractions in $\mathcal S$ with $|X|\leq n$, one can
choose a set $Y$ of contractions in $\mathcal S$ with $|Y|\leq m$ such that
any equal-trace projections $p,q\in\mathcal S$ with $\|[p,y]\|_2,\|[q,y]\|_2<1/m$ for every $y\in Y$
admit a unitary $u\in\mathcal S$ satisfying
\[
 \|upu^*-q\|_2<1/n,\qquad \|[u,x]\|_2<1/n\qquad(x\in X).
\]
Theorem~\ref{thm:main}(1) and the theorem of Cao, Yao and Zhou
\cite[Theorem~1.1]{CYZ26} imply that every intermediate factor
$\mathcal P\subseteq\mathcal Q\subseteq\mathcal M$ is uniformly super McDuff.
\end{remark}

\subsection{Relative commutants in tensor products}\label{sec:amplification}

Let $(\mathcal B,\tau_{\mathcal B})$ be a finite tracial von Neumann algebra,
and equip $\mathcal T=\mathcal M\vtensor \mathcal B$ with the product trace
$\tau_{\mathcal T}$.
The trace-preserving conditional expectation $E_{1\otimes \mathcal B}$
satisfies $E_{1\otimes \mathcal B}(a\otimes b)=\tau(a)(1\otimes b)$ for
$a\in \mathcal M$ and $b\in \mathcal B$.
We identify $\mathcal M^\omega$ and $\mathcal B^\omega$ with their images
in $\mathcal T^\omega$ via
$(x_n)_\omega\otimes1=(x_n\otimes1)_\omega$ and
$1\otimes(b_n)_\omega=(1\otimes b_n)_\omega$, respectively.

\begin{theorem}\label{thm:amplification}
For $\Mtail(\mathcal B)=(\mathcal P\otimes1)'\cap \mathcal T^\omega$ one has
\[
 \Minner'\cap\Mtail(\mathcal B)=(1\otimes \mathcal B)^\omega .
\]
\end{theorem}

\begin{proof}
Fix $m\ge2$. For $t=\sum_{j=1}^r\xi_j\otimes\eta_j$, with $\xi_j\in\mathcal M$
and $\eta_1,\ldots,\eta_r$ orthonormal in $L^2(\mathcal B)$, apply the operator
form of \eqref{eq:local} for $J=J_m$ to each $\xi_j$. Taking the $\ell^2$-norm
over $j$ and using the triangle inequality gives
\[
 \|t-E_{\mathcal P_m\vtensor\mathcal B}(t)\|_2
 \le C_{J_m}\sum_{s\in S_{J_m}}\|[u_s\otimes1,t]\|_2 .
\]
These finite sums are dense in $L^2(\mathcal T)$, since the second factors in
any finite tensor sum can be written in an orthonormal basis of their span.
Thus the estimate holds on $L^2(\mathcal T)$.
For $(b_n)_\omega\in\Mtail(\mathcal B)$, the right-hand side tends
to zero along $\omega$ at $t=b_n$, since $S_{J_m}$ is a finite subset
of $F'$. Conversely, each $u_g$, $g\in F'$, commutes with $\mathcal P_m$ for all
sufficiently large $m$. Thus
$\Mtail(\mathcal B)=\bigcap_{m\ge2}(\mathcal P_m\vtensor \mathcal B)^\omega$.

Let $x\in\Mtail(\mathcal B)$ with $\|x\|\leq 1$.
The choice of representatives in Proposition~\ref{prop:irr}, with
$E_{\mathcal P_{4k}\vtensor\mathcal B}$ in place of $E_{\mathcal P_{4k}}$, gives $x=(x_n)_\omega$ with $x_n$ a contraction
in $\mathcal P_{4l_n}\vtensor \mathcal B$ and $\lim_{n\to\omega}l_n=\infty$. Take $d$ as in that
proof and fix $n$ with $l_n\ge d$.
With $\id_{\mathcal B}$ the identity map on $\mathcal B$, the same endpoint
calculation gives, for $1\le i,j\le l_n$,
\[
 X_{ij}=(\alpha_0^{-i}\alpha_1^{-j}\otimes\id_{\mathcal B})(x_n)
 \in \mathcal P_{3l_n}\vtensor \mathcal B,\qquad
 E_{1\otimes\mathcal B}(X_{ij})=E_{1\otimes\mathcal B}(x_n).
\]

Let $H_n=F'\cap K_{J_{3l_n}}$ act on $L^2(\mathcal P_{3l_n})\otimes L^2(\mathcal B)$
by $\Ad(u_h\otimes1)$ for $h\in H_n$.
Its fixed subspace is $\C1\otimes L^2(\mathcal B)$, since $H_n$ fixes only
scalars in $L^2(\mathcal P_{3l_n})$ and acts trivially on $L^2(\mathcal B)$.
The fixed component of $X_{ij}$ is therefore $E_{1\otimes\mathcal B}(x_n)$.
Applying the convex hull argument leading to \eqref{eq:averaged-gap} to
$(X_{ij}-E_{1\otimes\mathcal B}(x_n))_{i,j}$ gives $h_n\in H_n$ with
\[
 \frac1{l_n^2}\sum_{i,j=1}^{l_n}\|[X_{ij},u_{h_n}\otimes1]\|_2^2
 \ge 2\|x_n-E_{1\otimes\mathcal B}(x_n)\|_2^2-1/n .
\]

Take $W=\{l_n+1,\ldots,2l_n\}$ and use the unitaries $z_n(h)$,
$h\in H_n$, from \eqref{eq:z}.
The projections $e^0_{W,k}e^1_{W,l}\otimes1$ commute with $\mathcal P_{3l_n}\vtensor \mathcal B$,
and $\tau_{\mathcal T}((e^0_{W,k}e^1_{W,l}\otimes1)a)=l_n^{-2}\tau_{\mathcal T}(a)$ for
$a\in \mathcal P_{3l_n}\vtensor \mathcal B$. Using orthogonality, the product
trace and the inverse shifts on the first tensor factor, we obtain
\[
 \|[x_n,z_n(h)\otimes1]\|_2^2
 =\frac1{l_n^2}\sum_{i,j=1}^{l_n}\|[X_{ij},u_h\otimes1]\|_2^2 .
\]
For $\varepsilon=0,1$, the shift estimate in the proof of
Proposition~\ref{prop:irr} gives
$\|\alpha_\varepsilon(z_n(h))-z_n(h)\|_2^2\le8/(l_n+1)$ for every $h\in H_n$.

Take $z_n=z_n(h_n)$ when $l_n\ge d$ and $z_n=1$ otherwise. On the set
$\{n:l_n\ge d\}\in\omega$ we have $z_n\in \mathcal P_{l_n+1}\cap \mathcal P$. Since
$\lim_{n\to\omega}l_n=\infty$, \eqref{eq:A} gives $z=(z_n)_\omega\in\Mtail\cap \mathcal P^\omega$.
The shift estimate and \eqref{eq:fixed} now give $z\in\Minner$. Taking
the ultralimit of the commutator bound for $h=h_n$ yields
\[
 \|[x,z\otimes1]\|_2^2\ge 2\|x-E_{1\otimes\mathcal B}^\omega(x)\|_2^2 .
\]
If $x$ commutes with $\Minner$, then $x=E_{1\otimes\mathcal B}^\omega(x)\in(1\otimes \mathcal B)^\omega$.
Scaling gives the same conclusion for arbitrary elements of
$\Minner'\cap\Mtail(\mathcal B)$. Conversely, $(1\otimes \mathcal B)^\omega$
lies in $\Mtail(\mathcal B)$ and commutes with $(\mathcal M\otimes1)^\omega$.
\end{proof}

\begin{corollary}\label{cor:tensor-center}
Let $\mathcal B$ be a finite tracial von Neumann algebra with separable predual. For every $\mathcal P\subseteq \mathcal Q\subseteq \mathcal M$,
\[
 \mathcal Z\bigl((\mathcal Q\vtensor \mathcal B)'\cap(\mathcal Q\vtensor \mathcal B)^\omega\bigr)
     =1\otimes \mathcal Z(\mathcal B_\omega).
\]
In particular, if $\mathcal B$ is a $\mathrm{II}_1$ factor, then $\mathcal Q\vtensor \mathcal B$
is super McDuff if and only if $\mathcal Z(\mathcal B_\omega)=\C1$.
\end{corollary}

\begin{proof}
Set $\mathcal S=\mathcal Q\vtensor \mathcal B$. Since
$\Minner\subseteq\mathcal S_\omega\subseteq\Mtail(\mathcal B)$,
Theorem~\ref{thm:amplification} gives
\[
 \mathcal Z(\mathcal S_\omega)\subseteq\mathcal S_\omega\cap(1\otimes \mathcal B)^\omega=1\otimes \mathcal B_\omega .
\]
Since $1\otimes \mathcal B_\omega\subseteq\mathcal S_\omega$, this implies
$\mathcal Z(\mathcal S_\omega)\subseteq1\otimes \mathcal Z(\mathcal B_\omega)$. For the reverse
inclusion, \cite[Lemma~5.3]{Mar18} gives
$1\otimes \mathcal Z(\mathcal B_\omega)\subseteq \mathcal Z((1\otimes \mathcal B)'\cap(\mathcal Q\vtensor \mathcal B)^\omega)$.
Thus $1\otimes \mathcal Z(\mathcal B_\omega)$ commutes with $\mathcal S_\omega$ and lies in
$1\otimes \mathcal B_\omega\subseteq\mathcal S_\omega$. This proves the center formula.
If $\mathcal B$ is a $\mathrm{II}_1$ factor, then $\mathcal S_\omega$ contains the
$\mathrm{II}_1$ factor $\mathcal Q_\omega\otimes1$ and hence is a $\mathrm{II}_1$
factor exactly when its center is scalar.
\end{proof}

\section{McDuff decompositions}\label{sec:decomposition}

In this section, we construct embeddings $\mathcal M\to \mathcal P$ which induce an embedding
$\mathcal M^\omega\to\Minner=\mathcal M'\cap \mathcal P^\omega$.
We use these embeddings to show that
$\Minner\not\subseteq \mathcal B^\omega$ for every amenable von Neumann
subalgebra $\mathcal B\subseteq \mathcal M$.

\begin{proposition}\label{prop:copies}
There are normal unital trace-preserving embeddings
$\Phi_n:\mathcal M\to\mathcal P$ for $n\ge1$ such that
\[
 \lim_{n\to\infty}\sup_{x\in \mathcal M,\,\|x\|\le1}\|[b,\Phi_n(x)]\|_2=0
 \qquad(b\in \mathcal M).
\]
\end{proposition}

\begin{proof}
For $k\ge1$, let $I_{k,-}$ and $I_{k,+}$ be the left and right halves of
$I_k^0=[2^{-k-1},2^{-k}]$, respectively. Affine rescaling onto $I_{k,-}$
induces a trace-preserving embedding $\iota_k:\mathcal M\to \mathcal L(F_{I_{k,-}})\subset \mathcal P$.
Fix $e\ne h\in F$ and let $h_k$ be its affine copy on $I_{k,+}$.
For the Borel function $\varphi$ from the proof of
Lemma~\ref{lem:endpoint-labels}, let $T_k=\varphi(u_{h_k})$. The trace
satisfies $\tau(f(T_k))=\int_0^1 f(t)\,dt$ for every bounded Borel $f$.
The subgroups supported on any finite collection of the half-intervals
generate their direct product. Hence $\mathcal A=W^*(T_k:k\ge1)$ carries the
product trace. For each $k$, $\mathcal A$ commutes with $\iota_k(\mathcal M)$ and
$\tau(a\,\iota_k(x))=\tau(a)\tau(x)$ for $a\in \mathcal A$ and $x\in \mathcal M$.

For a nonempty finite interval $W\subset\N$, set
$e_{W,k}=\prod_{j\in W\setminus\{k\}}\mathbf 1_{(0,\infty)}(T_j-T_k)$
for $k\in W$, with $e_{\{k\},k}=1$. As in Lemma~\ref{lem:endpoint-labels},
these projections are pairwise orthogonal and sum to $1$.
Set $W_n=\{n+1,\ldots,2n\}$ and
\[
 \Phi_n(x)=\sum_{k\in W_n} e_{W_n,k}\,\iota_k(x)\qquad(x\in \mathcal M).
\]
Since the $e_{W_n,k}$ commute with every $\iota_j(\mathcal M)$, the map
$\Phi_n:\mathcal M\to \mathcal P$ is a normal unital $*$-homomorphism. The product trace gives
\[
 \tau(\Phi_n(x))=\sum_{k\in W_n}\tau(e_{W_n,k})\tau(x)=\tau(x).
\]
Thus $\Phi_n$ is injective.

Fix $g\in F$ and set $d=\chi_0(g)$. On a neighborhood of $0$ we have
$g(t)=2^{-d}t$. Hence for all sufficiently large $k$,
\[
 \Ad(u_g)(T_k)=T_{k+d},\qquad \Ad(u_g)\circ\iota_k=\iota_{k+d}.
\]
Put $W=W_n$. For all sufficiently large $n$,
functional calculus gives $\Ad(u_g)(e_{W,k})=e_{W+d,k+d}$ for $k\in W$.
Set $p=\sum_{k\in W\cap(W+d)}e_{W,k}e_{W+d,k}$. Orthogonality then gives
\[
 p\,\Ad(u_g)(\Phi_n(x))
 =\sum_{k\in W\cap(W+d)}e_{W,k}e_{W+d,k}\,\iota_k(x)
 =p\,\Phi_n(x).
\]
As in the proof of Lemma~\ref{lem:endpoint-labels}, for $k\in W\cap(W+d)$
we have $e_{W,k}e_{W+d,k}=e_{W\cup(W+d),k}$, of trace $|W\cup(W+d)|^{-1}$.
Hence, for $n>|d|$,
\[
 \tau(1-p)=1-\frac{|W\cap(W+d)|}{|W\cup(W+d)|}=\frac{2|d|}{n+|d|}.
\]
Multiplying $\Ad(u_g)(\Phi_n(x))-\Phi_n(x)$ by $1-p$ on the left and using
$\|\Phi_n(x)\|=\|x\|$ gives
\[
 \|[u_g,\Phi_n(x)]\|_2
 \le 2\|x\|\,\tau(1-p)^{1/2}
 =2\|x\|\sqrt{\frac{2|d|}{n+|d|}} .
\]
The bound is uniform for $\|x\|\le1$, so the claimed convergence holds
when $b$ is a finite Fourier sum. For any $b\in \mathcal M$ and any such sum
$b_0$, we have $\|[b-b_0,\Phi_n(x)]\|_2\le2\|b-b_0\|_2\|x\|$.
The result follows by $L^2$-density of the finite Fourier sums.
\end{proof}

The embeddings $\Phi_n$ preserve the operator norm and the $2$-norm, so the map
\[
 \mathcal M^\omega\longrightarrow \mathcal P^\omega,\qquad
 (x_n)_\omega\longmapsto(\Phi_n(x_n))_\omega
\]
is a trace-preserving embedding. The uniform estimate of
Proposition~\ref{prop:copies} implies that its image commutes with $\mathcal M$
and hence lies in $\Minner$. For $\mathcal P\subseteq \mathcal Q\subseteq \mathcal M$, the
restrictions $\Phi_n|_{\mathcal Q}:\mathcal Q\to \mathcal P$ induce
$\mathcal Q^\omega\hookrightarrow \Minner\subseteq\mathcal Q_\omega$.

\begin{corollary}\label{cor:amenable}
For every amenable von Neumann subalgebra $\mathcal B\subseteq \mathcal M$,
\[
 \Minner\not\subseteq \mathcal B^\omega .
\]
\end{corollary}

\begin{proof}
Suppose $\Minner\subseteq \mathcal B^\omega$ and set
$d_n(x)=\|\Phi_n(x)-E_{\mathcal B}(\Phi_n(x))\|_2$ for $x\in \mathcal M$.
Since $(\Phi_n(x))_\omega\in\Minner\subseteq \mathcal B^\omega$, we have
$\lim_{n\to\omega}d_n(x)=0$. Let $(x_j)_{j\ge1}$ be $L^2$-dense in the
unit ball of $\mathcal M$. For each $k$, the set
$\{n:\max_{1\le j\le k}d_n(x_j)<1/k\}$ belongs to $\omega$.
Choose $n_k$ from this set so that $n_k\uparrow\infty$.
The estimate $|d_n(x)-d_n(y)|\le\|x-y\|_2$, density and homogeneity
now give $d_{n_k}(x)\to0$ for every $x\in \mathcal M$.
Applying \cite[Corollary~2.5]{IS21} to the homomorphisms
$\Phi_{n_k}:\mathcal M\to \mathcal M$ and the amenable subalgebra $\mathcal B$ shows that $\mathcal M$ is
amenable. A conditional expectation $\mathbb B(\ell^2(F))\to \mathcal M$,
composed with $\tau$ and restricted to $\ell^\infty(F)$, would then give
a left-invariant mean on $F$, contradicting the nonamenability established
after Lemma~\ref{lem:means}.
\end{proof}

\begin{proof}[Proof of Theorem~\ref{thm:main}(2)]
Suppose $\mathcal P\subseteq \mathcal Q\subseteq \mathcal M$ and $\mathcal Q\cong \mathcal N\vtensor \mathcal R$. Use this
isomorphism to identify $\mathcal Q$ with $\mathcal N\vtensor \mathcal R$.
The factor $\mathcal N$ has separable predual. If $\mathcal N_\omega=\C1$, then
Marrakchi's result~\cite[Proposition~5.2]{Mar18} gives
\[
 \Minner\subseteq \mathcal Q_\omega\subseteq(\mathcal N\otimes1)'\cap \mathcal Q^\omega
 \subseteq(1\otimes \mathcal R)^\omega .
\]
This contradicts Corollary~\ref{cor:amenable} applied to the amenable
subalgebra $1\otimes \mathcal R\subseteq \mathcal M$. Thus $\mathcal N_\omega\ne\C1$.
The Ioana--Spaas center formula \cite[Corollary~2.6]{IS19} and
Theorem~\ref{thm:main}(1) give
\begin{equation}\label{eq:center-formula}
 \mathcal Z(\mathcal N_\omega)\otimes1=\mathcal Z(\mathcal Q_\omega)=\C1 .
\end{equation}
Since $\mathcal N_\omega\ne\C1$ and $\mathcal Z(\mathcal N_\omega)=\C1$, $\mathcal N_\omega$ is
nonabelian. McDuff's characterization \cite{McD70} yields
$\mathcal N\cong \mathcal N\vtensor \mathcal R\cong \mathcal Q$. Thus every such $\mathcal N$ is super McDuff,
and $\mathcal Q$ admits no McDuff decomposition.
\end{proof}

For every tensor factorization as in Theorem~\ref{thm:main}(2), an
isomorphism $\mathcal N\cong\mathcal Q$ takes $\mathcal N_\omega$ onto
$\mathcal Q_\omega$ and sends any amenable von Neumann subalgebra
$\mathcal A\subseteq\mathcal N$ to an amenable subalgebra of $\mathcal M$.
Since $\Minner\subseteq\mathcal Q_\omega$, Corollary~\ref{cor:amenable}
gives $\mathcal N_\omega\not\subseteq\mathcal A^\omega$.

\section{Subfactor index}\label{sec:slope-index}

Let $\chi:F\to\Z^2$ be the abelianization map in \eqref{eq:slopes}.
For $\Lambda\leq\Z^2$, let $\mathcal Q_\Lambda=\mathcal L(\chi^{-1}(\Lambda))$.
The map $\Lambda\mapsto \mathcal Q_\Lambda$ is a bijection from the subgroups of
$\Z^2$ onto the intermediate algebras of $\mathcal P\subseteq \mathcal M$
\cite[Proposition~4.4]{BO23} (see also \cite[proof of Theorem~1.2]{AD26}).
Indeed, let $\mathcal P\subseteq\mathcal Q\subseteq\mathcal M$ and $g\in F$.
Since $u_g$ normalizes $\mathcal P$, bimodularity of $E_{\mathcal Q}$ gives
\[
 E_{\mathcal Q}(u_g)p=\Ad(u_g)(p)E_{\mathcal Q}(u_g)\qquad(p\in\mathcal P).
\]
Multiplying on the right by $u_g^*$ gives
$E_{\mathcal Q}(u_g)u_g^*\in\mathcal P'\cap\mathcal M=\C1$.
Thus $E_{\mathcal Q}(u_g)=c_g u_g$ and $c_g^2=c_g$. The set
$H=\{g\in F:u_g\in \mathcal Q\}$ is a subgroup containing $F'=\ker\chi$, and
$E_{\mathcal Q}(u_g)=\mathbf 1_H(g)u_g$. Hence $\mathcal Q=\mathcal L(H)=\mathcal Q_{\chi(H)}$.
Conversely, $u_g\in \mathcal Q_\Lambda$ exactly when $\chi(g)\in\Lambda$.

Set $\mathcal C_\Lambda=\mathcal M'\cap \mathcal Q_\Lambda^\omega$.
The inclusion $\mathcal C_\Lambda\subseteq \mathcal Q_\Lambda'\cap \mathcal Q_\Lambda^\omega$
is strict for $\Lambda=\{0\}$, since
$\mathcal C_{\{0\}}=\Minner\subsetneq\mathcal P_\omega$ by the proof
of Theorem~\ref{thm:main}(1).

For a finite-index, finite-depth inclusion $\mathcal N\subseteq \mathcal S$ of hyperfinite
$\mathrm{II}_1$ factors, the index of Ocneanu's central sequence subfactor
$\mathcal S'\cap \mathcal N^\omega\subseteq \mathcal S'\cap \mathcal S^\omega$ is the global index of
$\mathcal N\subseteq \mathcal S$ (see Kawamuro~\cite[\S2(1)--(3)]{Kaw99}). This equals the
original Jones index when $\mathcal S=\mathcal N\rtimes G$ for an outer action of a finite
group $G$. In the theorem below both relative commutants are taken with
respect to $\mathcal M$, even when the upper factor
$\mathcal Q_{\Lambda_2}$ is properly contained in $\mathcal M$.

\begin{theorem}\label{thm:slope-index}
For $\Lambda_1\leq\Lambda_2\leq\Z^2$, the inclusion
$\mathcal C_{\Lambda_1}\subseteq\mathcal C_{\Lambda_2}$ is an irreducible
inclusion of $\mathrm{II}_1$ factors, and
\[
 [\mathcal C_{\Lambda_2}:\mathcal C_{\Lambda_1}]
   =[\mathcal Q_{\Lambda_2}:\mathcal Q_{\Lambda_1}]=[\Lambda_2:\Lambda_1].
\]
\end{theorem}

\begin{proof}
Let $\mathcal Q_i=\mathcal Q_{\Lambda_i}$ and $\mathcal C_i=\mathcal C_{\Lambda_i}$.
By Proposition~\ref{prop:irr},
\[
 \Minner\subseteq\mathcal C_1\subseteq\mathcal C_2\subseteq\Mtail,
 \qquad \mathcal C_1'\cap\mathcal C_2\subseteq\Minner'\cap\Mtail=\C1.
\]
Thus both $\mathcal C_i$ are finite factors containing the $\mathrm{II}_1$
factor $\Minner$ and hence are of type $\mathrm{II}_1$.

Call $x\in \mathcal M$ homogeneous of degree $r\in\Z^2$ if its Fourier support
lies in $\chi^{-1}(r)$. For any $g\in F$ with $\chi(g)=r$, these elements
form $u_g\mathcal P$. Since $u_g$ normalizes $\mathcal P$, degrees add under multiplication
and change sign under adjoints.

For $\varepsilon=0,1$, we first construct a unitary
$w_\varepsilon\in\mathcal M_\omega$ represented by unitaries of degree
$\chi(a_\varepsilon)$.
Let $b_{\varepsilon,n}$ be the affine copy of $a_\varepsilon$ on the interval
of length $2^{-4n}$ adjacent to endpoint $\varepsilon$, extended by the identity. Its endpoint slopes give $\chi(b_{\varepsilon,n})=\chi(a_\varepsilon)$.
For $W_n=\{n+1,\ldots,2n\}$ and all sufficiently large $n$, define
\[
 w_{\varepsilon,n}=\sum_{k\in W_n} e^\varepsilon_{W_n,k}\,\alpha_\varepsilon^{k-n}(u_{b_{\varepsilon,n}}),
\]
using the projections of Lemma~\ref{lem:endpoint-labels}.
The translates of $b_{\varepsilon,n}$ are supported within $2^{-4n}$ of
$\varepsilon$ because $a_\varepsilon$ contracts toward that endpoint.

For~$k\in W_n\cup(W_n+1)$, the distance from $\varepsilon$ to the label interval
$I_k^\varepsilon$ is at least $2^{-(2n+2)}>2^{-4n}$ when $n\ge2$.
Thus the translated unitaries commute with the projections
$e^\varepsilon_{W_n,k}$, which are orthogonal and sum to $1$. It follows that $w_{\varepsilon,n}$
is unitary. The projections $e^\varepsilon_{W_n,k}$ belong to $\mathcal P$,
and conjugation preserves degree, so $w_{\varepsilon,n}$ has degree
$\chi(a_\varepsilon)$. For the remaining $n$, take
$w_{\varepsilon,n}=u_{b_{\varepsilon,n}}$.

The formula for $w_{\varepsilon,n}$ gives
\[
 w_{0,n}\in \mathcal L(F_{[0,2^{-n-1}]}),\qquad
 w_{1,n}\in \mathcal L(F_{[1-2^{-n-1},1]}).
\]
The two intervals are disjoint, so $[w_{0,n},w_{1,n}]=0$. Given $g\in F'$,
both intervals are fixed pointwise by $g$ for all sufficiently large $n$,
and hence $[u_g,w_{\varepsilon,n}]=0$ for such $n$.
Thus $w_\varepsilon=(w_{\varepsilon,n})_\omega\in\Mtail$.
For large $n$, $a_{1-\varepsilon}$ fixes the support of $b_{\varepsilon,n}$ pointwise.
By the shift formulas following Lemma~\ref{lem:endpoint-labels} and commutation
of the shifts, $\alpha_{1-\varepsilon}(w_{\varepsilon,n})=w_{\varepsilon,n}$.
For $k\in W_n\cap(W_n+1)$, the same formulas show that left multiplication by
$e^\varepsilon_{W_n,k}e^\varepsilon_{W_n+1,k}$ selects the term with coefficient
$\alpha_\varepsilon^{k-n}(u_{b_{\varepsilon,n}})$ in both $w_{\varepsilon,n}$ and $\alpha_\varepsilon(w_{\varepsilon,n})$. Thus
$p^\varepsilon_{W_n,W_n+1}(\alpha_\varepsilon(w_{\varepsilon,n})-w_{\varepsilon,n})=0$, and
\eqref{eq:mismatch} gives
\[
 \|\alpha_\varepsilon(w_{\varepsilon,n})-w_{\varepsilon,n}\|_2^2
 \leq 4\frac{|W_n\triangle(W_n+1)|}{|W_n\cup(W_n+1)|}
 =\frac{8}{n+1}.
\]
Both shifts therefore fix $w_\varepsilon$, so \eqref{eq:fixed} gives $w_\varepsilon\in\mathcal M_\omega$.
For $r=(r_0,r_1)\in\Z^2$, let $v_{r,n}=w_{0,n}^{r_0}w_{1,n}^{r_1}$.
Then $v_{r,n}$ is homogeneous of degree $r$, and
$v_r=(v_{r,n})_\omega\in\mathcal C_2$ whenever $r\in\Lambda_2$.

Choose a set $S\subseteq\Lambda_2$ of representatives for $\Lambda_2/\Lambda_1$.
For $r\in S$, choose $g_r\in F$ with $\chi(g_r)=r$. The coset
$\chi^{-1}(r+\Lambda_1)=g_r\chi^{-1}(\Lambda_1)$ gives the summand
$u_{g_r}L^2(\mathcal Q_1)$ in the orthogonal decomposition
\[
 L^2(\mathcal Q_2)=\bigoplus_{r\in S}u_{g_r}L^2(\mathcal Q_1).
\]
Thus $[\mathcal Q_2:\mathcal Q_1]=|S|$ by the dimension formula \cite{Jon83}.

Since $\chi^{-1}(\Lambda_1)$ is normal in $F$, the expectation $E_{\mathcal Q_1}$
commutes with $\Ad(u_g)$ for every $g\in F$. Thus, for $x\in\mathcal C_2$,
the element $E_{\mathcal Q_1}^\omega(x)$ commutes with all $u_g$, which generate $\mathcal M$,
and belongs to $\mathcal M'\cap \mathcal Q_1^\omega=\mathcal C_1$. Hence
$E_{\mathcal C_1}=E_{\mathcal Q_1}^\omega|_{\mathcal C_2}$ is the trace-preserving expectation
onto $\mathcal C_1$. For $r,s\in S$, the Fourier support of
$v_{r,n}^*v_{s,n}$ lies in $\chi^{-1}(s-r)$, so $E_{\mathcal C_1}(v_r^*v_s)=\mathbf 1_{\{r\}}(s)\,1$.
Thus $v_rL^2(\mathcal C_1)$, $r\in S$, are mutually orthogonal copies of
the standard right $\mathcal C_1$-module in $L^2(\mathcal C_2)$.

If $S$ is infinite, these copies give $[\mathcal C_2:\mathcal C_1]=\infty$.
Suppose $S$ is finite. Since $v_{r,n}$ and $u_{g_r}$ have the same degree,
$u_{g_r}^*v_{r,n}$ is a unitary in $\mathcal P\subseteq \mathcal Q_1$.
Thus $\mathcal Q_1$-bimodularity and Fourier truncation give, for $y\in \mathcal Q_2$,
\[
 v_{r,n}E_{\mathcal Q_1}(v_{r,n}^*y)=u_{g_r}E_{\mathcal Q_1}(u_{g_r}^*y),\qquad
 \widehat{u_{g_r}E_{\mathcal Q_1}(u_{g_r}^*y)}
   =\mathbf 1_{\chi^{-1}(r+\Lambda_1)}\widehat y .
\]
These cosets partition $\chi^{-1}(\Lambda_2)$, so
$y=\sum_{r\in S}v_{r,n}E_{\mathcal Q_1}(v_{r,n}^*y)$ at every coordinate.
For $x\in\mathcal C_2$, write $x=(x_n)_\omega$ with $(x_n)$ bounded in $\mathcal Q_2$.
Applying the coordinate formula to $x_n$ and passing the finite sum to the
ultrapower gives $x=\sum_{r\in S}v_r E_{\mathcal C_1}(v_r^*x)$. Consequently
$L^2(\mathcal C_2)=\bigoplus_{r\in S}v_r L^2(\mathcal C_1)$ and
$[\mathcal C_2:\mathcal C_1]=|S|$.
\end{proof}

Taking $\Lambda_1=\{0\}$ and $\Lambda_2=\Z^2$ gives
$[\mathcal M_\omega:\Minner]=[\mathcal M:\mathcal P]=\infty$.

\begin{corollary}\label{cor:invariant-subalgebras}
Every nonscalar von Neumann subalgebra $\mathcal A\subseteq \mathcal M$ invariant under
conjugation by $F'$ is a super McDuff factor and admits no McDuff
decomposition.
\end{corollary}

\begin{proof}
Amrutam and Dudko~\cite[Theorem~1.2]{AD26} give $\mathcal A=\mathcal L(H)$ for some
nontrivial $H\trianglelefteq F$. Then $H$ contains $F'$
\cite[Theorem~4.3]{CFP96}, so $\mathcal P\subseteq \mathcal A\subseteq \mathcal M$.
The result follows from Theorem~\ref{thm:main}.
\end{proof}

\section*{Declaration of AI assistance}

During the preparation of this article, the authors used ChatGPT and
Codex (OpenAI) for mathematical discussion, assistance in developing
and checking arguments, checking references, and editing the exposition.
The authors reviewed and revised the material and take full responsibility
for all mathematical statements, proofs, references, and the final text.

\end{document}